\documentclass[11pt]{amsart}
\usepackage[T1]{fontenc}
\usepackage{amsmath,amssymb}
\usepackage[margin=1.25in]{geometry}
\usepackage[hidelinks]{hyperref}
\author{Akbar Davoodi}
\title[Degree-monotone path saturation]{Degree-monotone path saturation with bounded average degree}

\newtheorem{theorem}{Theorem}[section]
\newtheorem{lemma}[theorem]{Lemma}
\newcommand{\mpg}{\operatorname{mp}}
\newcommand{\ceil}[1]{\left\lceil #1 \right\rceil}

\begin{document}
	\vspace*{-1cm}
\begin{abstract}
Let $\sigma_q(n)$ be the fewest edges in an $n$-vertex graph that has no degree-monotone path on $q+1$ vertices and gains one whenever a missing edge is inserted. We prove $\sigma_4(n)=7n/6+O(1)$, answering an asymptotic question of Caro, Lauri, and Zarb, and $\sigma_5(n)=5n/4+O(1)$. At $q=4$ we characterize the graphs attaining $7n/6$ edges. At $q=5$ we give the exact value $5n/4$ when $12\mid n$. The lower bounds $\sigma_q(n)\geq\lceil 7n/6\rceil$ for $n>q\geq4$ and $\sigma_q(n)\geq n+\lceil(n-3)/4\rceil$ for $n>q\geq5$ follow from restrictions on the subgraph induced by vertices of degree at least three. A construction using cycles gives $\sigma_q(n)\leq 8n/5+O(q^2)$ for $n>q\geq5$, with an absolute implied constant. For $q\geq8$ and $n\geq15(q-1)$ the error is $O(q)$. 
\end{abstract} \maketitle

\section{Introduction}

In ordinary graph saturation, one seeks an $n$-vertex graph with as few edges as possible that avoids a fixed graph $F$ and contains a copy of $F$ after any edge insertion. Erd\H{o}s, Hajnal, and Moon settled this problem for cliques~\cite{EHM}. K\'aszonyi and Tuza studied saturation for families of forbidden graphs and obtained results for paths~\cite{KT}. See~\cite{Survey} for a survey of this theory.

A path is \emph{degree-monotone} if the degrees of its vertices in the ambient graph occur in weakly increasing or weakly decreasing order. Write $\mpg(G)$ for the maximum number of vertices on such a path in $G$. Caro, Lauri, and Zarb studied this parameter and the maximum number of edges in a graph with bounded $\mpg(G)$~\cite{CLZPaths}. An edge insertion changes the degrees of its two endpoints. It can make an existing path degree-monotone, and it can also decrease $\mpg(G)$~\cite[Theorem~2.1]{CLZOps}.

For $q\geq1$, call $G$ \emph{$q$-saturated} if $\mpg(G)\leq q$ and $\mpg(G+xy)\geq q+1$ for every nonedge $xy$. Let $\sigma_q(n)$ be the minimum of $e(G)$ over all $q$-saturated graphs on $n$ vertices. This is the function $h(n,q+1)$ introduced by Caro, Lauri, and Zarb~\cite{CLZ}. They determined $h(n,k)$ for $2\leq k\leq4$~\cite[Proposition~3.1 and Theorem~3.3]{CLZ} and proved $h(n,k)\geq n$ for $n\geq3$ and $k\geq4$~\cite[Theorem~2.4]{CLZ}. For $k=5$, they proved $h(n,5)\leq7n/6+O(1)$ and asked whether $h(n,5)\sim7n/6$. For $k=6$, they gave a construction with $13n/7$ edges when $7\mid n$. Their general linear upper bounds had coefficients that grow with $k$, and they asked whether a uniform coefficient is possible~\cite[Theorems~2.5 and~2.7, Proposition~2.8, and Problems~7 and~8]{CLZ}. They also asked for improvements of the lower bound $h(n,k)\geq n$ for $k\geq5$ and of their upper bounds, and whether $h(n,k+1)\geq h(n,k)$ holds for all sufficiently large
$n$~\cite[Problems~4--6]{CLZ}. The 2021 revision of the saturation survey repeats the question about $h(n,5)$~\cite[Section~4.3, Problem~14]{Survey}. Caro and Tuza returned to saturation in their work on the coresponding maximum edge problem and the Albertson--Tur\'an problem~\cite[Section~6, item~3]{CT}. A recent preprint of He~\cite[Theorems~3 and~4]{He} states the bounds $h(n,k)\geq n+\ceil{(n-3)/\min\{3(k-1),14\}}$ for $k\geq5$ and $n\geq3$, and $h(n,k)\leq5n/3+O(k^3)$ for $k\geq7$ and $n\geq(k-1)(k-2)+9(k-4)$.

\begin{theorem}\label{thm:main} Let $n>q\geq4$. Then 
	\begin{align*} \sigma_q(n)&\geq \ceil{7n/6},\\ \sigma_q(n)&\geq n+\ceil{(n-3)/4} &&\text{if }q\geq5,\\ \sigma_q(n)&\leq \frac85n+6(q-1)^2 &&\text{if }q\geq5. 
	\end{align*} Moreover, 
	\begin{align*} \sigma_4(6m)&=7m, &\sigma_4(6m+1)&=7m+2 && (m\geq1),\\ \sigma_5(12m)&=15m &&&& (m\geq1), 
	\end{align*} and $\sigma_4(n)=7n/6+O(1)$ and $\sigma_5(n)=5n/4+O(1)$. If $q\geq8$ and $n\geq15(q-1)$, then $\sigma_q(n)\leq 8n/5+20(q-1)$. 
\end{theorem}

The lower bound at $q=4$ matches the earlier construction on $6m$ vertices~\cite[Theorem~2.5]{CLZ} and settles the asymptotic part of \cite[Problem~7]{CLZ}. Theorem~\ref{thm:equality} describes all extremal graphs at those orders. The two lower bounds improve the bound $h(n,k)\geq n$ for all $k\geq5$ and $n\geq k$, as requested in \cite[Problem~6]{CLZ}. The constructions improve the leading coefficients of the upper bounds in \cite[Theorems~2.5 and~2.7]{CLZ} for every $k\geq6$, which addresses \cite[Problem~5]{CLZ}. Theorem~\ref{thm:main} also improves the leading ceofficients of both bounds in~\cite{He}.

The upper bounds together give $\sigma_q(n)\leq2n$ for $q\geq5$ and $n\geq90(q-1)$. Indeed, the linear error bound gives this for $q\geq8$ as soon as $n\geq50(q-1)$, and the quadratic error bound suffices for $5\leq q\leq7$. This answers \cite[Problem~8]{CLZ} for sufficiently large $n$ as a function of $q$. The upper bound of~\cite{He} likewise has a leading coefficient independent of $k$. Some restriction on $n$ is necessary: if $n\leq q$, then no graph of order $n$ contains a path on $q+1$ vertices, so $K_n$ is the only $q$-saturated graph of order $n$ and $\sigma_q(n)=\binom n2$.

Theorem~\ref{thm:main} also bears on the monotonicity question \cite[Problem~4]{CLZ}. Since $h(n,4)\leq n+1$ by~\cite[Theorem~3.3]{CLZ}, the first lower bound gives $h(n,4)\leq h(n,5)$ for all $n\geq5$. Comparing the bound $\sigma_5(n)\geq n+(n-3)/4$ with the bound $\sigma_4(n)\leq7n/6+21/2$ from Section~\ref{sec:upper} gives $h(n,5)\leq h(n,6)$ for all $n\geq135$. Moreover, $h(n,6)=5n/4+O(1)$ shows that the construction with $13n/7$ edges is not optimal for sufficiently large multiples of seven, as anticipated in the discussion of \cite[Problem~4]{CLZ}.

The lower bounds use edge insertions between vertices whose degrees are at least those of all their neighbors. Every new increasing path then ends with the inserted edge. This limits the components induced by vertices of degree two and the tree components induced by vertices of degree at least three. For the upper bounds we construct graphs with paths of order $q$ that can end at a vertex whose degree increases by one. An edge between two copies can then extend such a path by one vertex.

\section{Structural restrictions}\label{sec:structure}

All graphs are finite and simple unless a multigraph is specified. The order of a path is its number of vertices. We read every degree-monotone path in the direction in which the degrees are weakly increasing. In this direction each step goes to a neighbor of at least the current degree. A vertex is a \emph{local maximum} if its degree is at least that of each of its neighbors.

\begin{lemma}\label{lem:max} Suppose $x$ and $y$ are nonadjacent local maxima of $G$. Any increasing path in $G+xy$ avoiding the new edge is increasing in $G$. An increasing path using $xy$ uses it as its last edge, and its prefix before that edge was increasing in $G$. 
\end{lemma}

\begin{proof} The increase at $x$ or $y$ allows no new incraesing step on any old edge. Each of the two vertices now has degree strictly larger than that of all its old neighbors. Therefore the second endpoint of $xy$ on an increasing path must be its last vertex. 
\end{proof}

For the lower bounds, let $G$ be $q$-saturated on $n>q\geq4$ vertices. Set \[ B=\{v\in V(G):d_G(v)\geq3\},\qquad H=G[B]. \] The next lemma includes a leaf restriction related to \cite[Lemma~2.2]{CLZ}. We give the argument for the threshold condition and allow $G$ to be disconnected. He gives related edge insertion arguments for paths of degree two vertices in~\cite[Lemma~2 and Theorem~3]{He}.

\begin{lemma}\label{lem:low} 
Every component of $G$ meets $B$. Each component of the graph induced by the degree two vertices is a path on at most two vertices. There is at most one leaf in $G$. If there is a leaf, it is adjacent to the unique maximum degree vertex $z$, with $d_G(z)\geq4$. In that case no path component on two degree two vertices has an endpoint adjacent to $z$. 
\end{lemma}

\begin{proof} A noncomplete component must contain at least $q+1$ vertices, since an insertion within it affects no other component. A cycle component has order at most $q$. A path component of order $j\geq3$ has a degree-monotone path of order $j-1$, so the only possible noncomplete path component is a path on $q+1$ vertices. In this path, join the first vertex to the penultimate one. A degree-monotone path using all its vertices would have to start at the remaining leaf, whose only neighbor is the unique vertex of degree three. Its order would then be at most two. This rules out the path component. The only remaining components of maximum degree at most two are $K_1,K_2,K_3$.

If one of these complete components exists, choose a vertex $x$ in it and a maximum degree vertex $y$ in the rest of $G$. The rest is nonempty since $n>q\geq4$. Lemma~\ref{lem:max} applies. A new increasing path crossing from $x$ to $y$ has order at most four. The opposite direction is possible only if $d_G(y)\leq d_G(x)\leq2$. Then the component of $y$ is also one of $K_1,K_2,K_3$, so the same bound holds. This excludes all three complete components.

The degree two vertices induce a union of paths, possibly with single vertex components. Each such path has an endpoint adjacent to $B$, since otherwise the entire component of $G$ would have maximum degree at most two. If a degree two path has order $t$, following it to a neighbor in $B$ gives $t+1\leq q$. Suppose $t\geq3$ and choose an interior vertex $x$ of this path and a global maximum $z$ of $G$. The edges incident to $x$ originally had equal degree endpoints, so raising $x$ creates no new increasing steps on those edges. Raising $z$ also creates no such steps on old edges. An increasing path using the new edge $xz$ must end with $x,z$. Before $x$ it can contain vertices on just one side of the degree two path and possibly a leaf. There are at most $t-2$ degree two predecessors, so the resulting path has order at most $t+1\leq q$. This contradicts saturation and gives $t\leq2$.

Suppose a leaf $a$ is nonadjacent to a global maximum $z$. After inserting $az$, the degree of $a$ becomes two and $z$ has strictly larger degree than all other vertices. A path reaching $a$ through its old neighbor can have at most two degree two predecessors. It cannot start at another leaf, since a path joining two leaves through vertices of degree two would be a whole component of maximum degree two in $G$. On old edges, the only possible new increasing step leads into $a$ from its old neighbor of degree two. A path that uses that step and avoids $az$ ends at $a$ and has order at most three. A path that uses $az$ ends with $a,z$ and has order at most four. Thus every leaf is adjacent to every global maximum. If there is a leaf, its neighbor $z$ is consequently the unique global maximum. Joining two leaves at $z$ could only create new paths of order at most three, using the two raised leaves and possibly $z$. Thus there is at most one leaf. If $d_G(z)=3$ in the presence of a leaf,
$z$ is the only vertex in $B$, and its two remaining neighbors are the ends of a degree two path. This gives $n=4$, so $d_G(z)\geq4$.

Finally, suppose $a$ is the leaf at $z$ and $z,x,y$ are consecutive vertices with $x,y$ of degree two. Insert $ax$. The only affected old comparisons are on $az,zx,xy$. The first two retain their strict order and the last originally allowed both directions. An increasing path using $ax$ starts with $a,x$, of degrees two and three, and can continue only to $z$, the unique maximum. This contradicts saturation. 
\end{proof}

Let $b=|B|$, $s=e(G)-n$, and $m_H=e(H)$. Write $\ell$ for the number of leaves and $u$ for the number of degree two vertices. By Lemma~\ref{lem:low}, there are no isolated vertices, so $n=b+u+\ell$, and the neighbor of a leaf lies in $B$. Hence every edge leaving a component of the graph induced by the degree two vertices ends in $B$. The degree sum over $B$ is $2e(G)-2u-\ell=2s+2b+\ell$. Of these incidences, $2m_H$ come from edges within $B$ and $\ell$ from edges to leaves. Each component of the graph induced by the degree two vertices accounts for two of the remaining incidences, even if both edges go to the same vertex in $B$. Thus there are $s+b-m_H$ such components, each with at most two vertices. In the case of minimum degree two, the same count appears in~\cite[Equation~(3)]{He}. It follows that 
\begin{equation}\label{eq:count} 
	u\leq2(s+b-m_H),\qquad n\leq2s+3b+\ell-2m_H, \qquad b\leq2s+\ell. 
\end{equation} 
When $\ell=1$, the last inequality improves to $b\leq2s$ because the unique maximum has degree at least four. If a degree two component has just one vertex, the upper bound on $u$ in~\eqref{eq:count} decreases by one.

\section{The lower bound and equality at threshold four}\label{sec:four}

Call a local maximum \emph{deficient} if no increasing path of order $q$ in $G$ ends there. Lemma~\ref{lem:max} implies that any two deficient local maxima are adjacent. Every isolated vertex of $H$ is a deficient local maximum. Indeed, the low degree prefix of an increasing path ending there has order at most two by Lemma~\ref{lem:low}. Hence $H$ has at most one isolated vertex and $m_H\geq\lfloor b/2\rfloor$. From~\eqref{eq:count}, \begin{equation}\label{eq:even} 
	n\leq 2s+2b+\ell+(b\bmod 2).
 \end{equation}

If $\ell=0$, then $b\leq2s$ immediately gives $n\leq6s$. If $\ell=1$, the bound holds unless $b=2s$ and $m_H=s$, in which case \eqref{eq:count} only gives $n\leq6s+1$. Here $H$ has total degree $b$ and at most  one isolated vertex. Every vertex therefore has degree at most two in $H$. The unique maximum $z$ of $G$ has degree at least four and one leaf neighbor, so it has a degree two neighbor. Lemma~\ref{lem:low} shows that this neighbor is a single vertex component of the degree two graph. The loss of one vertex in~\eqref{eq:count} gives $n\leq6s$ in this case as well. Thus $e(G)=n+s\geq\lceil7n/6\rceil$.

We now describe the equality case for $q=4$. The multigraph in the description may have parallel edges. Its specified matching covers every vertex.

\begin{theorem}\label{thm:equality} 
Let $n>4$. A graph $G$ of order $n$ is $4$-saturated with $e(G)=7n/6$ if and only if it is obtained from a loopless cubic multigraph with a specified perfect matching by subdividing each edge outside the matching twice. 
\end{theorem}

\begin{proof} For the forward implication let $n=6s$. We first exclude a leaf. Suppose $\ell=1$, and let $z$ be the unique maximum. If $b\leq2s-2$, then~\eqref{eq:even} gives $n<6s$. If $b=2s-1$, equality in~\eqref{eq:count} requires $m_H=(b-1)/2$ and every degree two component to have order two. Since $H$ has at most one isolated vertex, it is then the union of a matching and one isolated vertex. The degree of $z$ in $H$ is at most one, so $z$ has a degree two neighbor, contradicting Lemma~\ref{lem:low}.

If $b=2s$, equality requires $m_H=s$ and exactly one degree two component of order one. As above, $d_H(z)\leq2$, and the degree sum over $B$ now gives $d_G(z)=4$ and degree three at all   other vertices of $B$. Since no order two component can be incident to $z$, and an order one component has at most one incidence at $z$, we must   have $d_H(z)=2$. The total degree in $H$ is $b$, so $H$ has an isolated vertex $w\ne z$. Inserting the edge from the leaf $a$ to $w$ causes no new increasing steps on old edges. The new degrees of $a,w$ are two and four, the old neighbor of $a$ has degree four, and all old neighbors of $w$ have degree at most two. Thus an increasing path using $aw$ has order at most two. This contradicts saturation and proves $\ell=0$.

Equality with $\ell=0$ forces $b=2s$, $m_H=b/2$, and every degree two component to have order two. All vertices in $B$ have degree three in $G$. The graph $H$ is a perfect matching, or consists of a three vertex path, an isolated vertex, and disjoint edges. In the second case, an endpoint of the three vertex path has an incident degree two pair. This pair followed by the three vertices of the path is an increasing path of order five, which is impossible.

Each vertex of $B$ thus has one    neighbor in $H$ and two incident edges to degree two vertices. A pair of adjacent degree two vertices cannot both have the same neighbor $a$ in $B$. To see this, suppose they are $x,x^*$ and let $a'$ be the matching neighbor of $a$. Insert $xa'$. The only component of the induced graph on vertices of new degree at least   three that changes is now the triangle on $a,x,a'$, of degrees $3,3,4$. An increasing path that uses both $a$ and $x$ has at most one degree two predecessor, since their only degree two neighbor is $x^*$ and $x^*$ has no other degree two neighbor. An increasing path using at most two of the three high vertices has at most two degree two predecessors. Therefore no increasing path of order five is created. This excludes a loop when each degree two pair is suppressed.

Conversely, construct $G$ from the specified multigraph. An increasing path can use a pair of degree two vertices followed by the two ends of a matching edge, and it can use at most two vertices of each degree. Thus $\mpg(G)=4$. For a degree three vertex $a$, write $a'$ for its matching neighbor. For a degree two vertex $x$, write $x^*$ for its degree two neighbor and call its degree three neighbor its owner. We check the three types of missing edges.
\begin{itemize} 
\item For two degree three vertices $a,c$, choose a degree two neighbor $x$ of $a'$. After inserting $ac$, use the path $x^*,x,a',a,c$.
\item For a degree two vertex $x$ with owner $a$ and a degree three vertex $c\ne a$, let $y$ be the other degree two neighbor of $a$. Use $y^*,y,a,x,c$. The loopless hypothesis gives $y^*\ne x$. 
\item For degree two vertices $x,y$, let $c$ be the owner of $y$. The path is $x^*,x,y,c,c'$, with $x^*\ne y$ since $xy$ is a nonedge.
\end{itemize} 
Each displayed path has increasing degrees after the insertion. A count gives $e(G)=7n/6$, proving the characterization. 
\end{proof}

\section{A stronger lower bound for larger thresholds}\label{sec:five}

Continue with $n>q\geq5$. For a component $C$ of $H$, define $T(C)=\sum_{v\in V(C)}(d_G(v)-3)$ and put 
\begin{equation}\label{eq:T} 
T=\sum_C T(C)=2s+\ell-b. 
\end{equation}

\begin{lemma}\label{lem:trees} 
Among the components of $H$ that are trees, at most one has $T(C)\leq1$. If $G$ has a leaf, no tree component has $T(C)=0$. 
\end{lemma}

\begin{proof} An increasing path ending in $H$ begins with at most two degree two vertices or with a single leaf. After entering $H$, it stays in one component of $H$. A tree component with $T(C)=0$ contains a deficient local maximum. For order at most two, every vertex has that property. For larger order, take an internal vertex $v$. All vertices of $C$ have degree three in $G$. An increasing path ending at $v$ can be extended to an unused neighbor of $v$ in $C$, since the part of the path in the tree approaches $v$ through at most one of its branches. Thus there cannot be such a path of order $q$ ending at $v$.

Suppose $C$ is a tree with $T(C)=1$. Its unique vertex $w$ of degree four in $G$ is a local maximum. A degree three internal vertex of $C$ nonadjacent to $w$ would be a deficient local maximum by the same extension argument, using its degree three neighbors. We may thus assume that every internal vertex of $C$ other than $w$ is adjacent to $w$. The tree has depth at most two when rooted at $w$. Any increasing path ending at $w$ has at most three vertices of $C$ and therefore has order at most five. This makes $w$ deficient if $q\geq6$.

It remains to consider $q=5$ when $w$ is not deficient. An increasing path of order five ending at $w$ must enter $C$ at a leaf $y$ at depth two. Let $v$ be the parent of $y$. The vertex $y$ is a local maximum of degree three in $G$. If $y$ is deficient, it gives the required vertex. Otherwise, an increasing path of order five ending at $y$ must use at least three vertices of $C$ and cannot use $w$, whose degree is four. Its last three vertices must therefore be $x,v,y$, where $x$ is another child of $v$. Since $d_G(v)=3$, there is only one possible $x$. The same reasoning shows that every increasing path of order five ending at $x$ contains $y$. The vertices $x$ and $y$ are nonadjacent local maxima, so Lemma~\ref{lem:max} shows that $xy$ cannot create an increasing path of order six. This contradiction proves that every such tree contains a deficient local maximum. Vertices in separate components of $H$ are nonadjacent, so at most one tree component has $T(C)\leq1$.

If $G$ has a leaf, its neighbor is the unique global maximum of degree at least four. A deficient cubic local maximum cannot be adjacent to it. Adding an edge from the deficient local maximum to the global maximum would allow an increasing path using the new edge only in that direction and only as its last edge. Since the cubic endpoint is deficient, Lemma~\ref{lem:max} yields a contradiction. This excludes every tree with $T(C)=0$. 
\end{proof}

Let $t$ be the number of tree components of $H$. Each other commponent has at least as many edges as vertices, so $m_H\geq b-t$. Lemma~\ref{lem:trees} gives $2t\leq T+2$ if $\ell=0$ and $2t\leq T+1$ if $\ell=1$. Substituting into~\eqref{eq:count} and~\eqref{eq:T} gives \[ n\leq2s+b+\ell+2t=4s+2\ell-T+2t\leq4s+3. \] This proves $\sigma_q(n)\geq n+\ceil{(n-3)/4}$ for $q\geq5$.

\section{Constructions}\label{sec:upper}

The constructions in~\cite[Theorems~2.5 and~2.7]{CLZ} use disjoint copies of small saturated graphs. To verify an insertion between copies, they check paths that pass through the inserted edge. The following condition suffices for such insertions and also allows us to reach arbitrary graph orders. Say that a graph $F$ has the \emph{endpoint property} at $q$ if for each vertex $x$ there is an $x$-ending path on $q$ vertices whose degree sequence is increasing when only the degree label of $x$ is increased by one. This is a statement about labels on a path of $F$.

\begin{lemma}\label{lem:fill} Suppose $F$ is $q$-saturated, has the endpoint property at $q$, and has maximum degree at most $q-1$. Write $b_F=|V(F)|$ and $c_F=e(F)/b_F$. For $n\geq q$, write $n=ab_F+j$ with $a\geq0$ and $q\leq j<q+b_F$. Then 
\[ \sigma_q(n)\leq c_F(n-j)+(q-1)j-\binom q2. \] 
Any positive number of disjoint copies of $F$ is also $q$-saturated. 
\end{lemma}

\begin{proof} For an insertion between copies of $F$, choose an endpoint $x$ whose original degree is at most that of the other endpoint. Both degrees increase by one. Follow the path of order $q$ ending at $x$ in its copy and append the other endpoint. This proves the assertion about copies of $F$.

For the given order $n$, take $a$ such copies and one graph $J$ of order $j$, the join of a $(q-1)$-vertex clique and an independent set of size $j-q+1$. The vertices of the independent set have degree $q-1$ and the clique vertices have degree $j-1$. If $j=q$, then $J=K_q$. If $j>q$, an increasing path uses at most one of the independent vertices, before the clique, so $\mpg(J)=q$. Inserting an edge in the independent set raises its endpoints to degree $q$, and they can be followed by the entire clique, giving order $q+1$. For an edge from a copy of $F$ to $J$, use the path ending in its $F$-endpoint and append the endpoint in $J$, whose original degree is at least $q-1$. The count of edges in $J$ is $(q-1)j-\binom q2$. 
\end{proof}

\subsection{Threshold four}

Let $F_4$ be the six vertex graph used in~\cite[Theorem~2.5]{CLZ}. It consists of an edge and two internally vertex disjoint three edge paths joining its ends. Theorem~\ref{thm:equality} also shows that $F_4$ is $4$-saturated. In the notation of Theorem~\ref{thm:equality}, if only the degree of a vertex $a$ of degree three is raised, the path $x^*,x,a',a$ ends at $a$ for a degree two neighbor $x$ of $a'$. If only the degree of a low vertex $x$ with owner $a$ is raised, and $y$ is the other low vertex with owner $a$, use $y^*,y,a,x$. This verifies the endpoint property. Lemma~\ref{lem:fill} gives $\sigma_4(n)\leq7n/6+21/2$. Taking only copies of $F_4$ gives $\sigma_4(6m)=7m$.

For order $6m+1$, let $S$ be obtained by subdividing the three edges incident to a vertex $D$ of $K_4$ once. Denote the other original vertices by $A,B,C$ and the subdivision vertices by $a,b,c$, respectively. The vertices of degree three span a triangle and an isolated vertex, and the degree two vertices are independent. Thus $\mpg(S)=4$, attained by $a,A,B,C$. Up to a permutation of $A,B,C$ and their corresponding subdivision vertices, the missing edges are $DA,ab,Ab$. After these insertions, respectively, use \[ (b,B,C,A,D),\qquad (a,b,B,C,A),\qquad(c,C,B,b,A). \] Take $S$ together with $m-1$ copies of $F_4$. If an inserted edge from an $F_4$-vertex to $S$ has $F_4$-endpoint of degree at most that of its $S$-endpoint, the endpoint property gives a path of order five. For the other case, the edge joins a subdivision vertex of $S$, say $a$, to a degree three vertex $v$ of $F_4$. Use the path $b,B,A,a,v$. Thus the union is $4$-saturated with $7m+2$ edges, which attains the lower bound.

\subsection{Threshold five}

Take two disjoint triangles and join their corresponding vertices by three internally disjoint paths of length three. Call the resulting graph $F_5$. Its six triangle vertices have degree three, and its six other vertices have degree two. A longest increasing path has order five, using an adjacent low pair and one whole triangle. Every triangle vertex can end such a path, by entering at a different vertex of that triangle. This still works when only the degree label of the ending vertex is increased. For a degree two vertex $x$ whose triangle neighbor is $a$, one may enter the triangle at a different vertex using its low pair, traverse the triangle ending at $a$, and append $x$ with its raised degree label. The last five vertices give the endpoint property at $x$.

To check saturation, consider the three types of missing edges. For a nonedge between triangle vertices, enter one triangle through a degree two pair, traverse that triangle ending at the the endpoint in it, and append the other endpoint.   For nonadjacent degree two vertices $x,y$, let $x^*$ be the degree two neighbor of $x$. Follow $x^*,x,y$ by the three vertices of the triangle at $y$, starting at the neighbor of $y$. For a nonedge from a degree two vertex $x$ with triangle neighbor $a$ to a triangle vertex $b$, choose $c$ in the triangle of $a$ distinct from $a$ and $b$. Enter at $c$ through its associated degree two pair and continue with $a,x,b$. That pair avoids $x$, since distinct vertices in the same triangle belong to different joining paths. All three paths have order six and have increasing degrees after the insertion.

The graph $F_5$ has twelve vertices and fifteen edges. Lemma~\ref{lem:fill} gives $\sigma_5(n)\leq5n/4+34$ for $n\geq5$. Taking disjoint copies of $F_5$ and using the lower bound of Section~\ref{sec:five} gives $\sigma_5(12m)=15m$.

\subsection{An upper bound independent of the threshold}

Caro, Lauri, and Zarb~\cite[p.~560]{CLZ} gave an example with a single vertex adjacent to alternate vertices of an even cycle. He~\cite[Theorem~4]{He} arranges vertices of degree three in cycles and vertices of degree four in triangles. Here we use several cycles and require each added vertex to meet at least two long cycles. This lets us find a path through an unaffected cycle when the inserted edge changes the degree of a cycle vertex.

Put $r=q-1$, with $r\geq3$. Take disjoint cycles of order at most $r$, calling those of order $r$ long. Partition their vertices into sets of size four, each meeting at least two distinct long cycles. For each set add a hub adjacent to its four vertices. With $h$ hubs the resulting graph $F$ has $4h$ cycle vertices and $8h$ edges. The cycle vertices have degree three. The hubs have degree four and are pairwise nonadjacent. An increasing path stays in one cycle until it possibly ends at a hub. Thus $\mpg(F)=r+1=q$.

If only the label of a hub is raised, traverse an incident long cycle ending at a neighbor of that hub, and append the hub. If only the label of a cycle vertex $x$ is raised, traverse a long cycle other than the cycle of $x$, ending at a neighbor of the hub of $x$. Then append that hub and $x$. The latter path has order $q+1$, and its last $q$ vertices give the endpoint property. For an internal nonedge, the witnesses are as follows. 
\begin{itemize}
\item For vertices $x,y$ in different long cycles, traverse the cycle of $x$ ending at $x$ and append $y$ and its hub. 
\item For other pairs of cycle vertices, choose an endpoint $x$ in a short cycle if one exists, and either endpoint otherwise. The hub of $x$ meets a long cycle avoiding both endpoints. Traverse it ending at a neighbor of the hub and append the hub and $x$.
\item For a cycle vertex $x$ and a hub $z$ nonadjacent to it, traverse a long cycle other than the cycle of $x$, ending at a neighbor of the hub of $x$. Append that hub,
$x$, and $z$.
\item For two hubs $z,z'$, traverse a long cycle ending at a neighbor of $z$ and append $z,z'$. 
\end{itemize} 
Each path has order at least $r+2$ and has increasing degrees after insertion, so $F$ is $q$-saturated.

For a block of order $5r$, use four long cycles with the same cyclic labeling and make each set consist of the four vertices of one label. For $q\geq5$ we can use this block in Lemma~\ref{lem:fill} with $b_F=5r$ and $c_F=8/5$. Since $j\leq6(q-1)$, this gives $\sigma_q(n)\leq8n/5+6(q-1)^2$. When $5(q-1)\mid n$, disjoint copies already give $\sigma_q(n)\leq8n/5$.

For a smaller error at arbitrary orders, suppose $r\geq7$. We first show that the same construction is possible for every order $5h$ with $h\geq2r$. Choose the largest even integer $p$ with $pr\leq4h$. Since $p$ is even, so is $4h-pr$. If $4h-pr=2$, decrease $p$ by two. In both cases $pr\geq2h$, since the initial choice satisfies $pr>4h-2r$ and $h\geq2r$. The remainder $4h-pr$ is now a nonnegative even integer other than $2$, so it is a sum of threes and fours. Use $p$ long cycles and fill the remaining order with cycles of orders three and four. Pair the long cycles and match corresponding vertices within each pair of cycles. There are at least $h$ disjoint pairs of vertices from distinct long cycles. Allocate one pair to each hub, then allocate the remaining $2h$ cycle vertices arbitrarily, two per hub. This gives the required partition and exactly $8h$ edges.

Now suppose $n\geq15r$ and let $d\in\{0,1,2,3,4\}$ be the residue of $n$ modulo five. For $d=0$ the preceding construction applies directly. For $d>0$, take the four-cycle block with cycle order $r-d\geq3$ and join it to $K_d$, giving a graph $P$ of order $5(r-d)+d$. The block has at least $15$ vertices. Each new universal vertex has degree at least $14+d$, whereas the block vertices have degree at most $4+d$ before insertion and $5+d$ afterwards. Thus in an increasing path the universal vertices can occur only after the block vertices. Appending all $d$ universal vertices to a longest increasing path in the block gives a longest increasing path in the join. The same argument applies after any insertion within the block. It follows that $P$ is $q$-saturated and has minimum degree at least four.

The remaining $n-|V(P)|$ vertices are a multiple of five and number at least $10r$. Use the construction with $h\geq2r$ on these vertices. Any insertion between the two graphs is handled by the endpoint property of this latter graph, whose maximum degree is four. Finally, \[ e(P)-\frac85|V(P)|=5d(r-d)+\binom d2-\frac85d\leq20r. \] This gives $\sigma_q(n)\leq8n/5+20(q-1)$ for $q\geq8$ and $n\geq15(q-1)$ and completes the proof of Theorem~\ref{thm:main}.

\end{document}